\documentclass[11pt,a4paper]{article}
\usepackage[T1]{fontenc}
\usepackage{lmodern,amsmath,amssymb,amsthm,mathtools,mathrsfs}
\usepackage[margin=27mm]{geometry}
\usepackage[colorlinks=true,linkcolor=blue!50!black,citecolor=blue!50!black,urlcolor=blue!50!black]{hyperref}
\usepackage{xcolor}
\usepackage{microtype}
\newtheorem{theorem}{Theorem}[section]

\newtheorem{definition}[theorem]{Definition}
\newtheorem{proposition}[theorem]{Proposition}
\newtheorem{corollary}[theorem]{Corollary}
\theoremstyle{remark}
\newtheorem{remark}[theorem]{Remark}

\newcommand{\R}{\mathbb R}
\newcommand{\ip}[2]{\langle #1,#2\rangle}

\newcommand{\cF}{\mathcal F}
\newcommand{\cS}{\mathcal S}
\newcommand{\cH}{\mathcal H}

\newcommand{\esssup}{\operatorname{ess\,sup}}

\title{Direct directional sensitivity for variational-hemivariational inequalities with nonlinear history dependence}
\author{Pawe\l{} Szafraniec}
\date{}
\begin{document}
\maketitle
\begin{abstract}
We study directional sensitivity of history-dependent variational--hemivariational
inequalities with a nonsmooth and nonmonotone Clarke contact law.
The abstract existence and causal sensitivity results are retained, while
the stationary differentiation problem is treated directly for weakly convex,
piecewise smooth scalar potentials with multivalued Clarke subgradients.
We prove an explicit Hadamard derivative formula for the scalar resolvent,
then establish strong directional differentiability in a distributed
$L^2$ problem. 

\end{abstract}

\section{Introduction}
Mathematical models of quasistatic viscoelastic contact often lead to inequalities with a
history-dependent term. We are inspired by the work of Sofonea and his collaborators on
contact problems and variational--hemivariational inequalities, particularly the
sensitivity study of Betz, Matei and Sofonea \cite{BMS} and the treatments in
\cite{SM,MOS}, see also \cite{convergence}. It can be asked, how the displacement changes when
forces, material parameters and memory terms are perturbed.

While this work is purely theoretical, we think of applications where we consider contact laws described in part by Clarke subdifferentials, which may be both
multivalued and nonmonotone. A relaxed monotonicity assumption provides uniqueness, but
additional regularity is needed for directional differentiability. Classical results
on variational inequalities \cite{Mignot,Haraux} and more recent sensitivity
analyses of generalized equations and obstacle-type problems \cite{Wachsmuth,CW}
provide useful points of comparison. Our approach first
reduces the time-dependent inequality to a stationary solution map and a causal fixed-point
problem. It then establishes an abstract Hadamard sensitivity principle for nonlinear
memory and verifies its stationary assumptions directly for piecewise smooth scalar
Clarke laws and then problem in $L^2$. 

Section~2 gives the problem and the preliminary estimates, Section~3 treats joint
sensitivity and nonlinear memory, Section~4 derives explicit contact sensitivity
formulas. The results presented do not cover general elliptic operators, which would be a natural continuation of this work.

\section{Stationary reduction and preliminary estimates}

Let $V$ and $X$ be real separable Hilbert spaces, with inner products
$(\cdot,\cdot)_V$ and $(\cdot,\cdot)_X$ and corresponding norms $\|\cdot\|_V$ and
$\|\cdot\|_X$. Denote by $V^*$ the dual of $V$, and by $\langle \xi,v\rangle$ the duality pairing between $\xi\in V^*$ and $v\in V$. 
The Riesz isomorphism $\mathcal R:V\to V^*$ is defined by
\[
 {\langle\mathcal Rv,w\rangle=(v,w)_V\qquad v,w\in V.}
\]
It is a linear isometric isomorphism: for every $v\in V$,
$\|\mathcal Rv\|_{V^*}=\|v\|_V$, and every $\xi\in V^*$ can be written uniquely as
$\xi=\mathcal Rv$. Accordingly, $\mathcal R^{-1}:V^*\to V$ is well defined.
The distinction between $V$ and $V^*$ matters when the principal operator takes
values in $V^*$, but proximal mapping acts on $V$.

Let $M\in\mathcal L(V,X)$, where $\mathcal L(V,X)$ is the space of bounded linear
operators from $V$ to $X$. 
We fix a nonempty closed convex set $U\subset V$.

For any Banach space $Y$, $C([0,T];Y)$ consists of continuous functions
$v:[0,T]\to Y$, and we use the supremum norm.
\[
 {\|v\|_{C([0,T];Y)}=\max_{0\le t\le T}\|v(t)\|_Y.}
\]
When the space $Y$ is evident, we abbreviate it as
$\|v\|_C$. In particular, the two instances of this notation used below mean, depending on the context
\[
 \begin{aligned}
  \|u\|_C&=\max_{t\in[0,T]}\|u(t)\|_V
     &&\text{for }u\in C([0,T];V),\\
  \|f\|_C&=\max_{t\in[0,T]}\|f(t)\|_{V^*}
     &&\text{for }f\in C([0,T];V^*).
 \end{aligned}
\]
For $1\le p<\infty$, $L^p(0,T;Y)$ denotes the space of strongly
measurable $Y$-valued functions with
\[
 \|v\|_{L^p(0,T;Y)}=
 \left(\int_0^T\|v(t)\|_Y^p\,dt\right)^{1/p}<\infty.
\]

For a locally Lipschitz function $J:X\to\R$, its Clarke directional derivative at
$x\in X$ in the direction $y\in X$ is
\[
 J^0(x;y)=\limsup_{z\to x,\,t\downarrow0}
              \frac{J(z+ty)-J(z)}{t}.
\]
It's Clarke subdifferential is 
\[
 \partial_CJ(x)=\{\eta\in X:
  (\eta,y)_X\le J^0(x;y)\ \text{for every }y\in X\}.
\]
It is a nonempty, convex, weakly compact set for a locally Lipschitz function on
a Hilbert space,

Let $\Theta$ be an open subset of a Banach space $E$. For fixed
$\theta\in\Theta$, suppose $A_{0,\theta}:V\to V^*$ is Lipschitz and strongly
monotone: there are constants $L_{0,\theta},m_{0,\theta}>0$ such that
\[
 \begin{aligned}
 \|A_{0,\theta}v-A_{0,\theta}w\|_{V^*}
    &\le L_{0,\theta}\|v-w\|_V,\\
 \langle A_{0,\theta}v-A_{0,\theta}w,v-w\rangle
    &\ge m_{0,\theta}\|v-w\|_V^2,
 \end{aligned}\qquad v,w\in V.
\]
Suppose also that $J_\theta:X\to\R$ is locally Lipschitz and satisfies
relaxed monotonicity and smallness condition
\begin{equation}\label{relaxed}
 J_\theta^0(x;y-x)+J_\theta^0(y;x-y)\le\alpha_\theta\|x-y\|_X^2,
 \qquad m_{0,\theta}-\alpha_\theta\|M\|^2\ge m>0.
\end{equation}
On each parameter neighborhood used in the arguments,
the relevant Lipschitz and monotonicity constants are chosen uniformly. More
precisely, for every parameter $\theta_0$ we use a neighborhood
$B_E(\theta_0,\delta)\cap\Theta$ on which a common positive lower bound $m$
and common upper bounds for the relevant Lipschitz constants hold.

\begin{definition}
By a causal memory operator, we understand 
\[
 \mathcal H_\theta:L^1(0,T;V)\longrightarrow C([0,T];V^*)
\]
whose output at time $t$ depends only on the input over $[0,t]$. Specifically,
causality means that, whenever $v=w$ almost everywhere in $(0,t)$,
\[
 (\mathcal H_\theta v)(t)=(\mathcal H_\theta w)(t).
\]
We impose the following quantitative version, called the causal
Lipschitz estimate, what is for some $k\ge0$,
\begin{equation}\label{volterra}
 \|\mathcal H_\theta v(t)-\mathcal H_\theta w(t)\|_{V^*}
 \le k\int_0^t\|v(s)-w(s)\|_V\,ds
 \quad \textrm{for } 0\le t\le T.
\end{equation}
The estimate implies causality because its right-hand side vanishes when the
inputs coincide up to time $t$. The constant $k$ may depend on the function but can be chosen uniformly in a neighborhood of that function.
\end{definition}
A basic example is a Volterra memory term
\[
 (\mathcal H_\theta v)(t)=\int_0^t K_\theta(t,s)v(s)\,ds,
\]
where $K_\theta(t,s)\in\mathcal L(V,V^*)$ is continuous and uniformly bounded.
Indeed, the operator-norm estimate on $K_\theta$ immediately yields
\eqref{volterra}. A nonlinear example will be treated in Section~3.1.

\textbf{Problem - Main Inequality}

For $f\in C([0,T];V^*)$ and $T>0$ find a function 
$u\in C([0,T];U)$ such that, $u(t)\in U$ for almost every $t\in(0,T)$ and
\begin{equation}\label{HVI}
 \displaystyle \ip{A_{0,\theta}u(t)+\cH_\theta u(t)-f(t)}{v-u(t)}  + J_\theta^0(Mu(t);M(v-u(t)))\ge0\qquad \textrm{for } v\in U.
\end{equation}

\subsection{The stationary solution map}
For a nonempty closed
convex set $U$, by $I_U$ we denote indicatior function, that is
\[
 I_U(v)=\begin{cases}0,&v\in U,\\+\infty,&v\notin U.\end{cases}
\]
For a proper convex lower semicontinuous functional $\Phi:V\to(-\infty,+\infty]$,
its convex subdifferential at $z\in V$ is
\[
 \partial\Phi(z)=\{\xi\in V^*: \Phi(v)\ge\Phi(z)
                    +\langle\xi,v-z\rangle\ \text{for all }v\in V\}.
\]
In particular, $\partial I_U(z)$ is the normal cone
\[
 N_U(z)=\{\lambda\in V^*:\langle\lambda,v-z\rangle\le0
                         \ \text{for all }v\in U\},\quad z\in U.
\]
The proximal mapping of $\Phi$, with parameter $\rho>0$, is the map
$\operatorname{prox}_{\rho\Phi}:V\to V$ defined by
\[
 \operatorname{prox}_{\rho\Phi}(y)
 =\mathop{\operatorname{argmin}}_{v\in V}
   \left\{\Phi(v)+\frac{1}{2\rho}\|v-y\|_V^2\right\}.
\]
These definitions allow us to
write the stationary inequality as an operator inclusion and to apply a
contraction argument.

Put $G_\theta(x)=J_\theta(x)+\alpha_\theta\|x\|_X^2/2$, $\Phi_\theta=G_\theta\circ M+I_U$ and $A_\theta=A_{0,\theta}-\alpha_\theta M^*M$. Condition \eqref{relaxed}, while restrictive, gives us monotonicity of $\partial_CG_\theta$.

\

Now we can define the stationary problem, i.e. one without the memory part, with right-hand side $h\in V^*$ as
\begin{equation}\label{inclusion}
 h\in A_\theta z+\partial\Phi_\theta(z),
\end{equation}
where $\partial$ denotes the convex subdifferential. Indeed $J_\theta^0(x;y)=G_\theta'(x;y)-\alpha_\theta(x,y)_X$, and sum and chain rules  give the equivalent inclusion $h\in A_{0,\theta}z+M^*\partial_CJ_\theta(Mz)+N_U(z)$.

 From \eqref{relaxed}, if $\eta_x\in\partial_CJ_\theta(x)$ and $\eta_y\in\partial_CJ_\theta(y)$, the equivalent formulation of relaxed monotonicity gives us
\begin{align*}
 (\eta_x-\eta_y,x-y)_X
 &=-\big[(\eta_x,y-x)_X+(\eta_y,x-y)_X\big]\\
 &\ge-\alpha_\theta\|x-y\|_X^2.
\end{align*}
Therefore the generalized subgradient of
$G_\theta(x)=J_\theta(x)+(\alpha_\theta/2)\|x\|_X^2$
is monotone.

The operator $A_\theta=A_{0,\theta}-\alpha_\theta M^*M$ is still strongly monotone. Indeed
\begin{align*}
 \langle A_\theta v-A_\theta w,v-w\rangle
 &=\langle A_{0,\theta}v-A_{0,\theta}w,v-w\rangle
    -\alpha_\theta\|M(v-w)\|_X^2\\
 &\ge(m_{0,\theta}-\alpha_\theta\|M\|^2)\|v-w\|_V^2
 \ge m\|v-w\|_V^2.
\end{align*}
Furthermore, the continuous convex functional $G_\theta\circ M$ and the indicator $I_U$ satisfy the usual convex sum rule, so
$\partial\Phi_\theta(z)=M^*\partial G_\theta(Mz)+N_U(z)$.

The condition $\xi\in\partial\Phi_\theta(z)$ means
$\Phi_\theta(v)\ge\Phi_\theta(z)+\langle\xi,v-z\rangle$ for all $v$, so for $z\in U$, this can equivalently be expressed by the inequality
\[
 \langle A_\theta z-h,v-z\rangle
   +G_\theta'(Mz;M(v-z))\ge0\quad v\in U .
\]
Since $G_\theta'(x;y)=J_\theta^0(x;y)+\alpha_\theta(x,y)_X$ and
$A_\theta=A_{0,\theta}-\alpha_\theta M^*M$, the two quadratic terms cancel, recovering the original inequality.

The proper convex lower semicontinuous functional $\Phi_\theta$ has a nonexpansive proximal mapping in $V$. If $L_A$ is a Lipschitz constant for $A_\theta$, the map
\[
 z\mapsto \operatorname{prox}_{\rho\Phi_\theta}
 (z-\rho\mathcal R^{-1}(A_\theta z-h))
\]
is a contraction for $0<\rho<2m/L_A^2$, since its Lipschitz constant is at most $(1-2\rho m+\rho^2L_A^2)^{1/2}$. Its unique fixed point is the solution of \eqref{inclusion}, denoted by $\cF_\theta(h)$. To verify this last assertion, recall the characterization of the proximal map:
\[
 x=\operatorname{prox}_{\rho\Phi_\theta}(y)
 \quad\Longleftrightarrow\quad
 \mathcal R(y-x)/\rho\in\partial\Phi_\theta(x).
\]
Taking $y=x-\rho\mathcal R^{-1}(A_\theta x-h)$ gives exactly
$h-A_\theta x\in\partial\Phi_\theta(x)$.

We derive the stationary Lipschitz estimate. Let
$z_j=\mathcal F_\theta(h_j)$, and choose
$\xi_j=h_j-A_\theta z_j\in\partial\Phi_\theta(z_j)$. Monotonicity of the convex subdifferential gives
\[
 0\le\langle\xi_1-\xi_2,z_1-z_2\rangle
 =\langle h_1-h_2,z_1-z_2\rangle
   -\langle A_\theta z_1-A_\theta z_2,z_1-z_2\rangle.
\]
The strong monotonicity of $A_\theta$ and the Cauchy--Schwarz inequality imply
$ m\|z_1-z_2\|_V^2\le\|h_1-h_2\|_{V^*}\|z_1-z_2\|_V$.
Hence, finally 
\begin{equation}\label{Flip}
 \|\cF_\theta(h_1)-\cF_\theta(h_2)\|_V\le m^{-1}\|h_1-h_2\|_{V^*}.
\end{equation}

\begin{proposition}\label{exist}
The problem \eqref{HVI} has a unique solution $u=\cS(\theta,f)\in C([0,T];U)$, characterized by
\begin{equation}\label{fixed}
 u(t)=\cF_\theta(f(t)-\cH_\theta u(t)).
\end{equation}
For a fixed $\theta$, $\|\cS(\theta,f_1)-\cS(\theta,f_2)\|_C\le m^{-1}e^{kT/m}\|f_1-f_2\|_C$.
\end{proposition}
\begin{proof}
By the definition of $\mathcal F_\theta$, an element $z\in U$ solves the stationary inequality with RHS $h$ exactly when $z=\mathcal F_\theta(h)$. In \eqref{HVI} the RHS at time $t$ is
\[
 h(t)=f(t)-(\mathcal H_\theta u)(t).
\]
Consequently, $u$ solves \eqref{HVI} if and only if it is a fixed point of the operator
\[
 (\mathscr T v)(t):=\mathcal F_\theta\bigl(f(t)-(\mathcal H_\theta v)(t)\bigr).
\]
We will prove that $\mathscr T$ has exactly one fixed point in $C([0,T];V)$. The continuity assumption on the memory term and the Lipschitz continuity of $\mathcal F_\theta$ guaranties that $\mathscr T$ maps $C([0,T];V)$ to $C([0,T];U)$.

Choose $b>0$ and endow $C([0,T];V)$ with the Bielecki norm
\[
 \|v\|_b=\sup_{0\le t\le T}e^{-bt}\|v(t)\|_V.
\]
Since $T$ is finite, $e^{-bT}\|v\|_C\le\|v\|_b\le\|v\|_C$. Thus this norm defines the same complete space as the ordinary supremum norm. For any $v_1,v_2$, the stationary Lipschitz estimate \eqref{Flip} and the causal estimate \eqref{volterra} produce
\begin{align*}
 e^{-bt}\|(\mathscr T v_1)(t)-(\mathscr T v_2)(t)\|_V
 &\le \frac{k}{m}e^{-bt}\int_0^t\|v_1(s)-v_2(s)\|_V\,ds\\
 &\le\frac{k}{m}\|v_1-v_2\|_b\,e^{-bt}\int_0^t e^{bs}\,ds\\
 &\le\frac{k}{mb}\|v_1-v_2\|_b.
\end{align*}
Taking the supremum over $t\in [0,T]$, chosing $b>k/m$ and using Banach fixed point theorem, proves existence of  a unique $u\in C([0,T];V)$ with $u=\mathscr Tu$. As each  $\mathscr T u$ belongs to $U$, we have actually $u\in C([0,T];U)$.

For the dependence on the right-hand side let $u_j=\mathcal S(\theta,f_j)$ and set $y(t)=\|u_1(t)-u_2(t)\|_V$. Subtract the two fixed-point equations and apply \eqref{Flip}:
\begin{align*}
 \|u_1(t)-u_2(t)\|_V
 &\le\frac1m\bigl\|(f_1-f_2)(t)-(\mathcal H_\theta u_1)(t)
          +(\mathcal H_\theta u_2)(t)\bigr\|_{V^*}\\
 &\le\frac1m\|f_1-f_2\|_C+\frac{k}{m}\int_0^t \|u_1(t)-u_2(t)\|_V\,ds.
\end{align*}
Now Gronwall's inequality gives us
\[
 y(t)\le \frac1m\|f_1-f_2\|_C e^{kt/m}.
\]
which proves the estimate, after taking the maximum over $t\in[0,T]$. 
\end{proof}

We record only the perturbation estimate needed below. If
$u_i=\cS(\theta_i,f_i)\in C([0,T];V)$ and
$h_2=f_2-\cH_{\theta_2}u_2\in C([0,T];V^*)$, then
\begin{align*}
 \|u_1(t)-u_2(t)\|_V
 &\le \frac1m\big\|(f_1-f_2)(t)
 -(\cH_{\theta_1}-\cH_{\theta_2})u_2(t)\big\|_{V^*}\\
 &\quad+\big\|\cF_{\theta_1}(h_2(t))
 -\cF_{\theta_2}(h_2(t))\big\|_V.+\frac{k}{m}\int_0^t\|u_1(s)-u_2(s)\|_V\,ds.
\end{align*}
Thus the difference of the right-hand sides and memory terms is measured in $V^*$,
while the difference of the states and of the stationary solution maps
is measured in $V$.
Put $y(t)=\|u_1(t)-u_2(t)\|_V$, $b=k/m$ and \[a(t) = \frac1m\big\|(f_1-f_2)(t)
-(\cH_{\theta_1}-\cH_{\theta_2})u_2(t)\big\|_{V^*}+\big\|\cF_{\theta_1}(h_2(t))
-\cF_{\theta_2}(h_2(t))\big\|_V\] 
Applying Grwonall
\[
 y(t)\le a(t)+b\int_0^t y(s)\,ds
 \quad\Longrightarrow\quad
 y(t)\le a(t)+b\int_0^t e^{b(t-s)}a(s)\,ds
\]
and Young's convolution inequality gives, for $1\le p<\infty$,
\[
 \|u_1-u_2\|_{L^p(0,T;V)}
 =\|y\|_{L^p(0,T)}
 \le e^{kT/m}\|a\|_{L^p(0,T)}.
\]
For $p=\infty$ the same estimate holds.

\section{Joint directional sensitivity with nonlinear memory}
We first recall the definition of  Hadamard directional differentiability. A map
$F:Y_1\to Y_2$ between two Banach spaces has a Hadamard directional derivative at
$x\in Y_1$ in direction $d\in Y_1$ if, for every sequence
$\tau_n\downarrow0$ and every $d_n\to d$ in $Y_1$ for which $x+\tau_nd_n$
is admissible there exists element in $Y_2$ denoted by $F'(x;d)$ such that
\[
 \frac{F(x+\tau_nd_n)-F(x)}{\tau_n} \to F'(x;d)
\]
strongly in $Y_2$.
For a locally Lipschitz
map, existence of the ordinary directional derivative in each fixed direction
implies the Hadamard property, since the error caused by replacing $d$ with
$d_n$ is bounded by the Lipschitz constant times $\|d_n-d\|_{Y_1}$.

Fix now $(\theta,f)$, set $u=\cS(\theta,f)$, $h=f-\cH_\theta u$, and let $\vartheta\in E$ and $d\in C([0,T];V^*)$ be parameter and external force directions. We introduce two importnant hypotheses
\begin{description}
\item[(D1)] On a measurable full-measure set $I\subset[0,T]$, for every $e\in V^*$, the limit
\begin{equation}\label{staticD}
 D_t(e)=\lim_{\tau\downarrow0,\,\vartheta_\tau\to\vartheta,\,e_\tau\to e}
 \frac{\cF_{\theta+\tau\vartheta_\tau}(h(t)+\tau e_\tau)-\cF_\theta(h(t))}{\tau}
\end{equation}
exists in $V$. Along each convergent perturbation sequence the quotient with $e_\tau=0$ is bounded in $L^\infty(0,T;V)$ uniformly in $\tau$. The same derivative may be assumed at specific times outside $I$ (in particular $T$).
\item[(D2)] For every $v\in L^\infty(0,T;V)$, the limit, which we will call memory derivative
\begin{equation}\label{memoryD}
 \mathscr D(v)=\lim_{\tau\downarrow0,\,\vartheta_\tau\to\vartheta}
 \frac{\cH_{\theta+\tau\vartheta_\tau}(u+\tau v)-\cH_\theta u}{\tau}
\end{equation}
exists in $C([0,T];V^*)$.
\end{description}
The convergence in (D1) is in the state norm $\|\cdot\|_V$, separately
for each $t\in I$. The convergence in (D2) is stronger in time: it means
\[
 \max_{0\le t\le T}\left\|
   \frac{\mathcal H_{\theta+\tau\vartheta_\tau}(u+\tau v)(t)
                    -\mathcal H_\theta u(t)}{\tau}
   -\mathscr D(v)(t)
 \right\|_{V^*}\longrightarrow0.
\]

The memory derivative in (D2) is automatically stable under changing
$v$ by $v_\tau$ such that $v_\tau \to v$ in $L^1(0,T;V)$, by \eqref{volterra}, whenever the
fixed-direction limit exists. It satisfies the same causal Lipschitz
inequality \eqref{volterra} with $\mathscr D$ in place of $\cH_\theta$.
Similarly, $D_t$ is Lipschitz in $e$ with constant $1/m$.

\begin{theorem}\label{transfer}
Under (D1)--(D2), $\cS$ has a joint Hadamard directional derivative in direction $(\vartheta,d)$ as a map into $L^p(0,T;V)$ for every $1\le p<\infty$. The derivative $w\in L^\infty(0,T;V)$ is the unique solution of
\begin{equation}\label{dfixed}
 w(t)=D_t\big(d(t)-\mathscr D(w)(t)\big)\quad\text{a.e. }t 
\end{equation}
At every time where \eqref{staticD} holds, the difference quotients converge strongly in $V$ to the right-hand side of \eqref{dfixed} at that time. Moreover, the memory difference quotients converge in $C([0,T];V^*)$ to $\mathscr D(w)$.
\end{theorem}
\begin{proof}
\smallskip\noindent\emph{Step 1.}
Let $e_1,e_2\in V^*$. Apply \eqref{Flip} to the two stationary quotients in \eqref{staticD} with the same parameter perturbation, once with direction $e_1$ and once with $e_2$. After dividing by $\tau$ and passing to the limit, we get
\begin{equation}\label{Dlip-expanded}
 \|D_t(e_1)-D_t(e_2)\|_V\le\frac1m\|e_1-e_2\|_{V^*}, 
 \qquad t\in I.
\end{equation}
Similarly, applying \eqref{volterra} to $u+\tau v_1$ and $u+\tau v_2$, dividing by $\tau$ and passing to the limit using (D2), we have
\begin{equation}\label{HDlip-expanded}
 \|\mathscr D(v_1)(t)-\mathscr D(v_2)(t)\|_{V^*}
 \le k\int_0^t\|v_1(s)-v_2(s)\|_V\,ds.
\end{equation}
In particular $\mathscr D(v)$ is continuous in time, and its dependence on $v$ is causal, as equality of two functions almost everywhere on $(0,t)$ implies equality of their memory derivatives at $t$.

We extend $D_t$ by zero on the null set $[0,T]\setminus I$. Given $v\in L^\infty(0,T;V)$, write
\[
 e_v(t)=d(t)-\mathscr D(v)(t).
\]
The function $e_v$ is continuous. At any $t\in I$, $D_t(e_v(t))$ is the limit, for example along $\tau=1/n$ and the constant parameter direction $\vartheta$, of
\[
 \frac{\mathcal F_{\theta+\tau\vartheta}(h(t)+\tau e_v(t))
            -\mathcal F_\theta(h(t))}{\tau}.
\]
Each of these functions of $t$ is continuous, since $h$ and $e_v$ are continuous and the stationary maps are Lipschitz. Therefore the pointwise limit is strongly measurable and essentially bounded. Indeed, from \eqref{Dlip-expanded} with $e_2=0$ and the uniform $L^\infty$ bound for $D_t(0)$ from (D1) we can see that
\[
 \|D_t(e_v(t))\|_V
 \le\|D_t(0)\|_V+\frac1m\|e_v\|_C.
\]
Therefore the operator
\[
 (\mathscr Gv)(t)=D_t\bigl(d(t)-\mathscr D(v)(t)\bigr)
\]
is well defined from $L^\infty(0,T;V)$ into itself.

\smallskip\noindent\emph{Step 2.}
Equations \eqref{Dlip-expanded} and \eqref{HDlip-expanded} give
\[
 \|(\mathscr Gv_1)(t)-(\mathscr Gv_2)(t)\|_V
 \le\frac{k}{m}\int_0^t\|v_1(s)-v_2(s)\|_V\,ds \quad \textrm{a.e. } t\in (0,T)
\]
Using again the weighted norm $\|v\|_b=\esssup_{0<t<T}e^{-bt}\|v(t)\|_V$, and  exactly the calculations as in the proof of Proposition~\ref{exist}, we obtain
\[
 \|\mathscr Gv_1-\mathscr Gv_2\|_b
 \le\frac{k}{mb}\|v_1-v_2\|_b.
\]
For $b>k/m$ the operator is a contraction, and the weighted $L^\infty$ space is complete, it has a unique fixed point $w$. This proves existence and uniqueness in \eqref{dfixed}.

\smallskip\noindent\emph{Step 3}
Let $\tau_n\downarrow0$, $\vartheta_n\to\vartheta$, and $d_n\to d$ be arbitrary. We set
\[
 \theta_n=\theta+\tau_n\vartheta_n,\qquad
 f_n=f+\tau_n d_n,\qquad
 u_n=\mathcal S(\theta_n,f_n),\qquad
 w_n=\frac{u_n-u}{\tau_n}
\],
and write
\[
 e(t)=d(t)-\mathscr D(w)(t),
\]
so we can see that $e\in C([0,T];V^*)$ and $w(t)=D_t(e(t))$ for almost every $t$. At these times introduce a special type of residual
\[
 r_n(t)=
 \frac{\mathcal F_{\theta_n}(h(t)+\tau_n e(t))
                 -\mathcal F_\theta(h(t))}{\tau_n}-D_t(e(t)).
\]
For $t\in I$ it converges to zero in $V$ using (D1). Now \eqref{Flip} gives us
\begin{align*}
 \|r_n(t)\|_V
 &\le \left\|\frac{\mathcal F_{\theta_n}(h(t))
                      -\mathcal F_\theta(h(t))}{\tau_n}\right\|_V
     +\frac1m\|e(t)\|_{V^*}+\|D_t(e(t))\|_V\\
 &\le C_0+2m^{-1}\|e\|_C+\|D_t(0)\|_V,
\end{align*}
where $C_0$ is the uniform bound from (D1) for the selected parameter sequence. The last expression is bounded almost everywhere independently of $n$. Hence the dominated convergence theorem gives
\begin{equation}\label{rLp-expanded}
 \|r_n\|_{L^p(0,T;V)}\longrightarrow0,
 \qquad 1\le p<\infty.
\end{equation}
We may put $r_n=0$ on the complement of $I$.

\smallskip\noindent\emph{Step 4}
Define 
\[
 \varepsilon_n=\|d_n-d\|_C+
 \left\|\frac{\mathcal H_{\theta_n}(u+\tau_n w)-\mathcal H_\theta u}{\tau_n}
           -\mathscr D(w)\right\|_C.
\]
The first term tends to zero by the choice of $d_n$, and the second tends to zero by (D2), hence $\varepsilon_n\to0$. Introduce also the actual inputs to the stationary solution maps,
\[
 h_n(t)=f_n(t)-\mathcal H_{\theta_n}u_n(t),
 \qquad h(t)=f(t)-\mathcal H_\theta u(t).
\]
We compute, after some rearrangement 
\begin{align*}
 \frac{h_n(t)-h(t)}{\tau_n}-e(t)
 &=d_n(t)-d(t)
  -\left[\frac{\mathcal H_{\theta_n}(u+\tau_n w)-\mathcal H_\theta u}{\tau_n}
             -\mathscr D(w)\right](t)\\
 &\quad-\frac{\mathcal H_{\theta_n}(u+\tau_n w_n)(t)
                   -\mathcal H_{\theta_n}(u+\tau_n w)(t)}{\tau_n}.
\end{align*}
The first two terms have norm at most $\varepsilon_n$. For the last one, the causal Lipschitz estimate implies
\[
 \left\|\frac{h_n(t)-h(t)}{\tau_n}-e(t)\right\|_{V^*}
 \le\varepsilon_n+k\int_0^t\|w_n(s)-w(s)\|_V\,ds.
\]
Using the definitions of $w_n$ and $r_n$, we have for almost every $t$,
\begin{align*}
 w_n(t)-w(t)
  &=\frac{\mathcal F_{\theta_n}(h_n(t))
                 -\mathcal F_\theta(h(t))}{\tau_n}-D_t(e(t))\\
  &=\frac{\mathcal F_{\theta_n}(h_n(t))
        -\mathcal F_{\theta_n}(h(t)+\tau_ne(t))}{\tau_n}
       +r_n(t).
\end{align*}
Hence,
\begin{align*}
 \|w_n(t)-w(t)\|_V
 &\le\frac1{m\tau_n}
       \|h_n(t)-h(t)-\tau_ne(t)\|_{V^*}+\|r_n(t)\|_V\\
 &=\frac1m\left\|\frac{h_n(t)-h(t)}{\tau_n}-e(t)\right\|_{V^*}
       +\|r_n(t)\|_V\\
 &\le\|r_n(t)\|_V+\frac{\varepsilon_n}{m}
      +\frac{k}{m}\int_0^t\|w_n(s)-w(s)\|_V\,ds.
\end{align*}

\smallskip\noindent\emph{Step 5.}
Introducing the notation
\begin{equation}\label{gengronwall}
 a_n(t)=\|r_n(t)\|_V+\frac{\varepsilon_n}{m},
 \qquad b=\frac{k}{m},\qquad
 y_n(t)=\|w_n(t)-w(t)\|_V.
\end{equation}
and using again Gronwall's inequality, for the last formula, we have
\[
 y_n(t)\le a_n(t)+b\int_0^t e^{b(t-s)}a_n(s)\,ds.
\]

We now take the $L^p(0,T)$ norm. Extend $a_n$ by zero outside $(0,T)$ and
write $q_b(t)=b e^{bt}\mathbf1_{[0,T]}(t)$. Young's convolution inequality gives
\begin{align*}
 \|y_n\|_{L^p(0,T)}
 &\le\|a_n\|_{L^p(0,T)}
       +\|q_b*a_n\|_{L^p(0,T)}\\
 &\le\bigl(1+\|q_b\|_{L^1(\R)}\bigr)
       \|a_n\|_{L^p(0,T)}.
\end{align*}
If $b>0$,we simply integrate
\[
 \|q_b\|_{L^1(\R)}=b\int_0^T e^{bt}\,dt=e^{bT}-1.
\]
If $b=0$, the convolution term vanishes and the same conclusion holds.
Consequently,
\begin{align*}
 \|w_n-w\|_{L^p(0,T;V)}
 &\le e^{bT}\|a_n\|_{L^p(0,T)}\\
 &\le e^{kT/m}
  \left(\|r_n\|_{L^p(0,T;V)}
       +\frac{T^{1/p}}{m}\varepsilon_n\right).
\end{align*}
The factor $T^{1/p}$ shows up, because $\varepsilon_n/m$ is constant in time:
\[
 \left(\int_0^T\left(\frac{\varepsilon_n}{m}\right)^p\,dt\right)^{1/p}
    =\frac{T^{1/p}}{m}\varepsilon_n.
\]
Finally, $\|r_n\|_{L^p(0,T;V)}\to0$ by \eqref{rLp-expanded}, and
$\varepsilon_n\to0$ by (D2) and $d_n\to d$ in the $C^0$-norm. The constants
$k,m,T$ do not depend on $n$. Thus
\[
 {\|w_n-w\|_{L^p(0,T;V)}\longrightarrow0
        \qquad(1\le p<\infty).}
\]

\smallskip\noindent\emph{Step 6: memory and pointwise limits.}
Because $w_n\to w$ in $L^1(0,T;V)$, the same causal estimate gives
\begin{align*}
 &\left\|\frac{\mathcal H_{\theta_n}u_n-\mathcal H_\theta u}{\tau_n}
                    -\mathscr D(w)\right\|_C\\
 &\qquad\le k\|w_n-w\|_{L^1(0,T;V)}
 +\left\|\frac{\mathcal H_{\theta_n}(u+\tau_n w)-\mathcal H_\theta u}{\tau_n}
                    -\mathscr D(w)\right\|_C\longrightarrow0.
\end{align*}
At a particular time $t_0$ where the stationary limit in (D1) is available, take the true remainder $r_n(t_0)$, rather than its arbitrary zero extension. Then $r_n(t_0)\to0$. Formula \eqref{gengronwall}, together with the already established $L^1$ convergence, gives $w_n(t_0)\to D_{t_0}(e(t_0))$ in $V$.
\end{proof}

\subsection{A class of nonlinear memory operators}
Let $Z$ be a separable Hilbert space, and set
$\Delta_T=\{(t,s):0\le s\le t\le T\}$.

\begin{definition}
We say that a function $N:\Theta\times V\to Z$ is globally Lipschitz in the state, locally uniformly in the parameter, if, for every
reference parameter $\theta_0\in\Theta$, there exist $\delta>0$ and
$L_N\ge0$ such that
\[
 {\|N(\theta,v)-N(\theta,w)\|_Z
       \le L_N\|v-w\|_V}
\]
for every $v,w\in V$ and every
$\theta\in B_E(\theta_0,\delta)\cap\Theta$. In particular, the states
$v,w$ are not restricted to a bounded set and the constant $L_N$ is the same for all parameters in the specified neighborhood.
\end{definition}
\begin{definition}

We say $N$ is locally Lipschitz in the parameter, uniformly on bounded states if for each $\theta_0\in\Theta$ and $R>0$, there are $\delta>0$ and
$L_{\theta_0,R}\ge0$ such that
\[
 \|N(\theta_1,v)-N(\theta_2,v)\|_Z
 \le L_{\theta_0,R}\|\theta_1-\theta_2\|_E
\]
whenever $\theta_1,\theta_2\in B_E(\theta_0,\delta)\cap\Theta$ and
$\|v\|_V\le R$. We also assume that $N(\theta,0)$ is bounded on such a
parameter neighborhood.
\end{definition}

Consider the general memory operator of the form
\begin{equation}\label{nonlinmemory}
 (\cH_\theta v)(t)=\int_0^t K_\theta(t,s)\,N(\theta,v(s))\,ds,
\end{equation}
where $K_\theta\in C(\Delta_T;\mathcal L(Z,V^*))$ is locally bounded and Hadamard directionally differentiable in that norm, and $N:E\times V\supset\Theta\times V\to Z$ is locally Lipschitz in $\theta$ uniformly on bounded sets, globally Lipschitz in state locally uniformly in $\theta$, with $N(\theta,0)$ locally bounded. Assume $N$ is jointly Hadamard directionally differentiable at $(\theta,u(s))$ for a.e. $s$ in every direction. 
\begin{proposition}\label{memoryexample}
The memory operator \eqref{nonlinmemory} satisfies \eqref{volterra} and (D2), with
\begin{equation}\label{memoryformula}
 \mathscr D(w)(t)=\int_0^t\big[B(t,s)N(\theta,u(s))
 +K_\theta(t,s)N'(\theta,u(s);\vartheta,w(s))\big]ds,
\end{equation}
where $B=K_\theta'(\vartheta)$.
\end{proposition}
\begin{proof}
Let $L_N$ be a locally Lipschitz constant for $N$ on the chosen parameter neighborhood and put
$K_*=\sup_{\theta',\,(t,s)\in\Delta_T}\|K_{\theta'}(t,s)\|$ on a sufficiently small parameter neighborhood. Then
\[
 \|N(\theta,v(s))\|_Z\le\|N(\theta,0)\|_Z+L_N\|v(s)\|_V.
\]
The right-hand side is integrable for $v\in L^1(0,T;V)$, so the integral in \eqref{nonlinmemory} is well defined. By subtracting two such integrals and using the local Lipschitz estimate,
\begin{align*}
 \|\mathcal H_\theta v(t)-\mathcal H_\theta w(t)\|_{V^*}
 &\le\int_0^t\|K_\theta(t,s)\|\,
          \|N(\theta,v(s))-N(\theta,w(s))\|_Z\,ds\\
 &\le K_*L_N\int_0^t\|v(s)-w(s)\|_V\,ds.
\end{align*}
This is exactly the causal Lipschitz estimate \eqref{volterra} with
$k=K_*L_N$. Notice that
$K_*$ and $L_N$ are uniform for $\theta$ in the chosen neighborhood, so
$k$ is also uniform there.

For completeness, we verify that the integral provides continuous
$V^*$-valued function of time. Put $F(s):=N(\theta,v(s)) \in L^1(0,T;Z)$. Given $t_n\to t$, we have
\begin{align*}
 &\|\mathcal H_\theta v(t_n)-\mathcal H_\theta v(t)\|_{V^*}
 \le  \int_0^{\min\{t_n,t\}}\|K_\theta(t_n,s)-K_\theta(t,s)\|_{\mathcal L(Z,V^*)}
                 \|F(s)\|_Z\,ds + K_*\int_{\min\{t_n,t\}}^{\max\{t_n,t\}}\|F(s)\|_Z\,ds\\
 &\quad\le \omega_K(|t_n-t|)\|F\|_{L^1(0,T;Z)}
           +K_*\int_{\min\{t_n,t\}}^{\max\{t_n,t\}}\|F(s)\|_Z\,ds,
\end{align*}
where
\[
 \omega_K(\delta)=\sup\bigl\{\|K_\theta(t_1,s)-K_\theta(t_2,s)\|:
  s\le\min(t_1,t_2),\ |t_1-t_2|\le\delta\bigr\}.
\]
Since $K_\theta$ is continuous on the compact set $\Delta_T$,
$\omega_K(\delta)\to0$ as $\delta\downarrow0$. Also,
$|\max\{t_n,t\}-\min\{t_n,t\}|\to0$ and $F\in L^1$, hence
\[
 \int_{\min\{t_n,t\}}^{\max\{t_n,t\}}\|F(s)\|_Z\,ds\longrightarrow0.
\]
Therefore $\mathcal H_\theta v(t_n)\to\mathcal H_\theta v(t)$ in $V^*$,
which proves $\mathcal H_\theta v\in C([0,T];V^*)$.

We now compute the directional derivative. Fix $w\in L^\infty(0,T;V)$, $\tau_n\downarrow0$ and $\vartheta_n\to\vartheta$.
For almost every $s$, the assumed Hadamard derivative of $N$ satisfies
\[
 D_n(s):=\frac{N(\theta+\tau_n\vartheta_n,u(s)+\tau_nw(s))-N(\theta,u(s))}{\tau_n}
 \longrightarrow D(s):=N'(\theta,u(s);\vartheta,w(s))\quad\text{in }Z.
\]
On the bounded range of the continuous functions $u$, the local parameter Lipschitz estimate and the uniform local Lipschitz estimate imply
\[
 \|D_n(s)\|_Z\le C\|\vartheta_n\|_E+L_N\|w(s)\|_V,
\]
and we see that right-hand side is an integrable and independent of $n$. The limit $D$ is strongly measurable as the almost everywhere limit of the measurable functions $D_n$. Dominated convergence proves $D_n\to D$ in $L^1(0,T;Z)$.

We also have
\begin{align*}
 &\frac{\mathcal H_{\theta+\tau_n\vartheta_n}(u+\tau_n w)(t)
                   -\mathcal H_\theta u(t)}{\tau_n}\\
 &\qquad=\int_0^t\frac{K_{\theta+\tau_n\vartheta_n}(t,s)-K_\theta(t,s)}{\tau_n}=N(\theta,u(s))(s)\,ds
       +\int_0^t K_{\theta+\tau_n\vartheta_n}(t,s)D_n(s)\,ds.
\end{align*}
The first integral converges uniformly in $t$, as the Hadamard differentiability of the kernel in $C(\Delta_T;\mathcal L(Z,V^*))$ gives uniform convergence of the kernel quotients to $B$ and $N(\theta,u(s))\in L^1$. For the second integral, we use
\begin{align*}
 &\left\|\int_0^t\bigl(K_n(t,s)D_n(s)-K(t,s)D(s)\bigr)\,ds\right\|_{V^*}\\
 &\qquad\le K_*\|D_n-D\|_{L^1(0,T;Z)}
       +\|K_n-K\|_{C(\Delta_T)}\|D\|_{L^1(0,T;Z)}.
\end{align*}
Both terms tend to zero uniformly in $t$. Combining the limits gives us \eqref{memoryformula} in the $C([0,T];V^*)$ norm, which is (D2).
\end{proof}

\section{Direct sensitivity without memmory terms}
\label{sec:realclarke}

For a locally Lipschitz
function $j:\mathbb R\to\mathbb R$ we suppose throughout this section to satisfy relaxed monotonicity, that is for some $\alpha\ge0$,
\begin{equation}\label{newhypo}
 (\xi_1-\xi_2)(r_1-r_2)\ge
 -\alpha|r_1-r_2|^2,
 \qquad \xi_i\in\partial_Cj(r_i).
\end{equation}
This is equivalent to \eqref{relaxed}, but we give this formulation, as it is more common in literature.

Define convexification
\begin{equation}\label{newconvex}
 g_\alpha(r)=j(r)+\frac{\alpha}{2}r^2.
\end{equation}

We now impose explicit assumptions that are easy to check in examples.
\begin{description}
\item[(C1)] $j:\mathbb R\to\mathbb R$ is locally Lipschitz and satisfies
\eqref{newhypo} for some $\alpha\ge0$.
\item[(C2)] There is a locally finite set of jump points $\Sigma\subset\mathbb R$
so that $j$ is twice continuously differentiable on every component of
$\mathbb R\setminus\Sigma$.  Its first and second derivatives have finite
one-sided limits at the jump points; at each $c\in\Sigma$,
\begin{equation}\label{newjump}
 p_-(c):=\lim_{r\uparrow c}j'(r)
 <\lim_{r\downarrow c}j'(r)=:p_+(c).
\end{equation}
The slopes $p'(r)=j''(r)$ and their one-sided limits are bounded
in absolute value by a common constant $L$.
\item[(C3)] For every
$\xi\in\partial_Cj(r)$,
$|\xi|\le C_j(1+|r|)$.
\end{description}

\subsection{Explicit derivatives}

Let $a>0$, $\gamma>0$, and assume
\begin{equation}\label{newsmall}
 \delta:=a-\gamma\alpha>0.
\end{equation}
For $H\in\mathbb R$ consider the scalar inclusion
\begin{equation}\label{newscalar}
 H\in ar+\gamma\partial_Cj(r).
\end{equation}
The scalar solution map will be denoted by
$\mathscr R_{a,\gamma}(H)=r$.

\begin{proposition}[Scalar Clarke sensitivity]\label{scalar-res}
Under (C1)--(C3) and \eqref{newsmall}, equation \eqref{newscalar}
has exactly one solution for every $H\in\mathbb R$.  The map
$\mathscr R_{a,\gamma}:\mathbb R\to\mathbb R$ is Lipschitz with
constant $\delta^{-1}$ and is Hadamard directionally differentiable.
Writing $r=\mathscr R_{a,\gamma}(H)$, its derivative in the scalar
direction $D$ is given by the following cases, which cover all possibilities:
\begin{enumerate}
\item If $r\notin\Sigma$, then
\begin{equation}\label{newderiv-smooth}
 \mathscr R_{a,\gamma}'(H;D)
 =\frac{D}{a+\gamma j''(r)}.
\end{equation}
\item If $r=c\in\Sigma$, set
$H_-=ac+\gamma p_-(c)$ and $H_+=ac+\gamma p_+(c)$.
If $H_-<H<H_+$, the derivative is zero.
\item If $r=c\in\Sigma$ and $H=H_-$, then
\begin{equation}\label{newderiv-left}
 \mathscr R_{a,\gamma}'(H;D)=
 \frac{\min(D,0)}{a+\gamma j''_-(c)}.
\end{equation}
\item If $r=c\in\Sigma$ and $H=H_+$, then
\begin{equation}\label{newderiv-right}
 \mathscr R_{a,\gamma}'(H;D)=
 \frac{\max(D,0)}{a+\gamma j''_+(c)}.
\end{equation}
\end{enumerate}
If $a_\tau=a+\tau b_\tau$, $H_\tau=H+\tau D_\tau$, where
$\tau\downarrow0$, $b_\tau\to b$ and $D_\tau\to D$, then
\begin{equation}\label{newparam-scalar}
 \frac{\mathscr R_{a_\tau,\gamma}(H_\tau)
             -\mathscr R_{a,\gamma}(H)}{\tau}
 \longrightarrow
 \mathscr R_{a,\gamma}'(H;D-br).
\end{equation}
\end{proposition}
\begin{proof}
\smallskip\noindent\emph{Step 1}
Take $r_1,r_2\in\mathbb R$ and selections
$\xi_i\in\partial_Cj(r_i)$.  By \eqref{newhypo},
\begin{align*}
 &(ar_1+\gamma\xi_1-ar_2-\gamma\xi_2)(r_1-r_2)\\
 &\qquad=a|r_1-r_2|^2
   +\gamma(\xi_1-\xi_2)(r_1-r_2)
 \ge\delta|r_1-r_2|^2.
\end{align*}
Thus two solutions of \eqref{newscalar} with the same $H$ must
coincide.  If $r_i$ correspond to $H_i$, the same inequality and
$|H_1-H_2||r_1-r_2|$ imply
\begin{equation}\label{newscalar-lip}
 |r_1-r_2|\le\delta^{-1}|H_1-H_2|.
\end{equation}

\smallskip\noindent\emph{Step 2}
The convexified function $g_\alpha$ from \eqref{newconvex}
is finite and convex.  Using \eqref{newconvex} in \eqref{newscalar} we can write it as the inclusion
\begin{equation}
 H\in(a-\gamma\alpha)r+\gamma\partial g_\alpha(r). \label{newconvex2}
\end{equation}
The right-hand side of \eqref{newconvex2} is subdifferential of strictly convex,
coercive function
\[
 r\longmapsto\frac\delta2r^2+\gamma g_\alpha(r).
\]
Hence the strictly convex functional
$\frac\delta2r^2+\gamma g_\alpha(r)-Hr$
has a unique minimizer.  Its first-order convex optimality
condition is exactly \eqref{newscalar}, proving existence.

\smallskip\noindent\emph{Step 3}
Away from $\Sigma$ we have $\partial_Cj(r)=\{j'(r)\}$, so the
stationary relation is the scalar equation
\[
 H=F(r),\qquad F(r):=ar+\gamma j'(r).
\]
On each smooth branch,
$F'(r)=a+\gamma j''(r)\ge\delta>0$.
At a jump $c\in\Sigma$, the Clarke subdifferential is
$\partial_Cj(c)=[p_-(c),p_+(c)]$; thus the force graph
contains a vertical segment
\[
 \{c\}\times[H_-,H_+],
 \qquad H_\pm=ac+\gamma p_\pm(c).
\]
The jump is strictly upward by \eqref{newjump}.  The inverse
$\mathscr R_{a,\gamma}$ is therefore constant and equal to $c$
on the entire closed load interval $[H_-,H_+]$.

\smallskip\noindent\emph{Step 4}
Let $r\notin\Sigma$.  Because $\Sigma$ is locally finite,
there is a neighborhood of $r$ containing no jump.  For a fixed
direction $D$, put $r_\tau=\mathscr R_{a,\gamma}(H+\tau D)$.
Estimate \eqref{newscalar-lip} gives $r_\tau\to r$ and
$|r_\tau-r|\le\tau|D|/\delta$.  Thus, for small $\tau$,
$H+\tau D=ar_\tau+\gamma j'(r_\tau)$.  Subtracting the equation
at $r$ and dividing by $\tau$ gives
\[
 D=a\frac{r_\tau-r}{\tau}
   +\gamma\frac{j'(r_\tau)-j'(r)}{r_\tau-r}
             \frac{r_\tau-r}{\tau}.
\]
If $r_\tau=r$, it is just zero and the same
conclusion follows. Otherwise use the mean value theorem for
$j'$ and continuity of $j''$.  Because the denominator tends to
$a+\gamma j''(r)>0$, we can obtain \eqref{newderiv-smooth}.

\smallskip\noindent\emph{Step 5}
Fix $r=c\in\Sigma$.  If $H_-<H<H_+$, then
$H+\tau D\in(H_-,H_+)$ for every sufficiently small $\tau$,
so $r_\tau=c$ and the derivative is zero.

Suppose next that $H=H_-$.  For $D\ge0$ and small $\tau$,
the perturbed RHS remains in $[H_-,H_+]$, hence $r_\tau=c$.
For $D<0$, strong monotonicity implies $r_\tau<c$ and
$r_\tau\to c$.  The equation uses the smooth branch to the left
\[
 \tau D=a(r_\tau-c)
       +\gamma\bigl(j'(r_\tau)-p_-(c)\bigr).
\]
Dividing by $\tau$ and the one-sided differentiability of the
left branch gives
\[
 D=(a+\gamma j''_-(c))
       \lim_{\tau\downarrow0}\frac{r_\tau-c}{\tau}.
\]
The denominator is at least $\delta$.  Therefore proving
\eqref{newderiv-left}.  The case $H=H_+$ is symmetrical.

\smallskip\noindent\emph{Step 6}
The calculations up until this point were for a fixed $D$.  If $D_\tau\to D$, we
apply \eqref{newscalar-lip} to the RHSs $H+\tau D_\tau$
and $H+\tau D$.  Their difference quotients differ by at most
$\delta^{-1}|D_\tau-D|$, which tends to zero.  Thus the
directional derivative is Hadamard.

Finally let $r_\tau=\mathscr R_{a_\tau,\gamma}(H_\tau)$.
We have
\[
 H+\tau D_\tau\in(a+\tau b_\tau)r_\tau
                     +\gamma\partial_Cj(r_\tau).
\]
After rearranging the terms we obtain
\[
 r_\tau=\mathscr R_{a,\gamma}
          \bigl(H+\tau(D_\tau-b_\tau r_\tau)\bigr).
\]
We see that $r_\tau$ converges to $r$ by strong monotonicity,
which can be seen explicitly from
\[
 \delta|r_\tau-r|
 \le\tau|D_\tau-b_\tau r_\tau|.
\]
The right side is small and, for sufficiently small $\tau$ and
can absorb the part involving $|r_\tau-r|$, hence
$r_\tau\to r$.  The directions
$D_\tau-b_\tau r_\tau$ then converge to $D-br$.  The
Hadamard derivative already established for the fixed $a$
proves \eqref{newparam-scalar}.
\end{proof}

\subsection{Contact problem in $L^2$}

Let $(S,\mathscr A,\mu)$ be a finite measure space,
$V=X=L^2(S)$, and let $g\in L^2(S)$.  The unilateral constraint
set is
\begin{equation}\label{newU}
 U_g=\{v\in L^2(S):v(x)\le g(x)\ \text{for a.e. }x\in S\}.
\end{equation}
Let $j$ satisfy (C1)--(C3),  and put
\begin{equation}\label{newJ}
 J(v)=\int_Sj(v(x))\,d\mu(x).
\end{equation}
with  Clarke
subdifferential of
\begin{equation}\label{newNemy}
 \partial_CJ(v)
 =\{\eta\in L^2(S):\eta(x)\in\partial_Cj(v(x))
                 \ \text{for a.e. }x\}.
\end{equation}

For each $a>\alpha$ and $h\in L^2(S)$ consider the
stationary variational-hemivariational inequality
\begin{equation}\label{newL2VI}
\begin{aligned}
 &u\in U_g,\\
 &a(u,v-u)_{L^2}+J^0(u;v-u)
 \ge(h,v-u)_{L^2}, \qquad v\in U_g.
\end{aligned}
\end{equation}
This problem fits Section 2 with $A_{0,a}=aI$, $M=I$,
$X=V=L^2(S)$ and $\theta=a$ with strong monotonicity
constant $m=a-\alpha>0$.

\begin{theorem}[Distributed Clarke sensitivity]\label{newdistributed}
Assume (C1)--(C3).  The unique solution of
\eqref{newL2VI} is
\begin{equation}\label{newL2solution}
 u(x)=\min\bigl\{g(x),\mathscr R_{a,1}(h(x))\bigr\}
 \qquad\text{for almost every }x\in S.
\end{equation}
The stationary solution map
$(a,h)\mapsto\mathcal F_a(h)$ from
$(\alpha,\infty)\times L^2(S)$ into $L^2(S)$ is jointly
Hadamard directionally differentiable at every $(a,h)$.
For a direction $(b,e)\in\mathbb R\times L^2(S)$, set
\[
 r(x)=\mathscr R_{a,1}(h(x)),\quad
 D(x)=e(x)-b r(x),\quad
 k(x)=\mathscr R_{a,1}'(h(x);D(x)).
\]
Then the derivative $q=\mathcal F_a'(h;b,e)$ is given by
\begin{equation}\label{newL2derivative}
 q(x)=\begin{cases}
 k(x),&r(x)<g(x),\\
 0,&r(x)>g(x),\\
 \min\{0,k(x)\},&r(x)=g(x).
 \end{cases}
\end{equation}
\end{theorem}
\begin{proof}

\smallskip\noindent\emph{Step 1}
For each fixed $x$, consider the strictly convex real
function on $(-\infty,g(x)]$,
\[
 \Psi_x(s)=\frac a2s^2+j(s)-h(x)s.
\]
Indeed,
$\Psi_x(s)=\frac{a-\alpha}{2}s^2
             +g_\alpha(s)-h(x)s$,
whose first term is strictly convex and whose second term is
convex.  Its unique unconstrained minimizer is
$r(x)=\mathscr R_{a,1}(h(x))$, by Proposition~\ref{scalar-res}.
A strictly convex function of one real variable decreases up
to its minimizer and increases thereafter.  Therefore its
unique minimizer on $(-\infty,g(x)]$ is
$\min\{g(x),r(x)\}$.  This proves the formula
\eqref{newL2solution} pointwise.

We now explain why the pointwise formula \eqref{newL2solution}
solves the variational--hemivariational inequality \eqref{newL2VI},
and why every solution of that inequality must have this form.
The measurability and $L^2$-integrability of the function defined by
\eqref{newL2solution} are verified in Step~2 below.

Write $r(x)=\mathscr R_{a,1}(h(x))$ and
$u(x)=\min\{g(x),r(x)\}$.  The scalar inclusion
\eqref{newscalar}, with $\gamma=1$, means that
\[
h(x)-ar(x)\in\partial_Cj(r(x))
\qquad\text{for a.e }x\in S.
\]
We want to find two functions $\xi,\lambda\in L^2(S)$ such that
\begin{equation}\label{pointwise-forces-explained}
	au(x)+\xi(x)+\lambda(x)=h(x),\qquad
	\xi(x)\in\partial_Cj(u(x))
	\quad\text{for a.e. }x\in S,
\end{equation}
and
\begin{equation}\label{pointwise-obstacle-explained}
	\lambda(x)\ge0,\qquad
	\lambda(x)=0\quad\text{when }u(x)<g(x).
\end{equation}
 Both $\eta$ and $\lambda$ are constructed pointwise, by distinguishing two cases.

If $r(x)\le g(x)$, then $u(x)=r(x)$, and we may choose
\[
\xi(x)=h(x)-au(x)\in\partial_Cj(u(x)),
\qquad \lambda(x)=0.
\]
If $r(x)>g(x)$, then $u(x)=g(x)$.  Choose the largest
scalar Clarke subgradient at $g(x)$, namely
\[
\xi(x)=\max\partial_Cj(g(x)).
\]
This is well defined because the scalar Clarke subdifferential
is a nonempty compact interval.  To see that
$\lambda(x):=h(x)-ag(x)-\xi(x)$ is nonnegative, apply
relaxed monotonicity \eqref{newhypo} at $r(x)$ and $g(x)$,
using $h(x)-ar(x)\in\partial_Cj(r(x))$ and
$\xi(x)\in\partial_Cj(g(x))$.  Since $r(x)>g(x)$,
\begin{align*}
	&(h(x)-ar(x)-\xi(x))(r(x)-g(x))
	\ge-\alpha(r(x)-g(x))^2,\\
	&h(x)-ag(x)-\xi(x)
	\ge(a-\alpha)(r(x)-g(x))>0.
\end{align*}
Hence $\lambda\ge0$ on this set, and $u=g$ there.
The selections are measurable under (C2), as the endpoint
$r\mapsto\max\partial_Cj(r)$ is a Borel function.
Furthermore, (C3) gives
$|\xi(x)|\le C_j(1+|u(x)|)$, so $\xi\in L^2(S)$;
then \eqref{pointwise-forces-explained} gives
$\lambda=h-au-\xi\in L^2(S)$.

Now fix an arbitrary $v\in U_g$.  Since $v(x)\le g(x)$, \eqref{pointwise-obstacle-explained} imply that 
\[
\lambda(x)(v(x)-u(x))\le0
\qquad\text{for almost every }x\in S.
\]
Multiply the identity in \eqref{pointwise-forces-explained}
by $v(x)-u(x)$ and integrate over $S$.  All terms are
integrable by the Cauchy--Schwarz inequality, and we obtain
\begin{align*}
	&a(u,v-u)_{L^2}+(\xi,v-u)_{L^2}
	-(h,v-u)_{L^2}\\
	&\qquad=-(\lambda,v-u)_{L^2}\ge0.
\end{align*}
Since $\xi\in\partial_CJ(u)$, 
\[
J^0(u;v-u)\ge(\xi,v-u)_{L^2}.
\]
Combining the last two inequalities gives
\[
a(u,v-u)_{L^2}+J^0(u;v-u)
\ge(h,v-u)_{L^2},
\]
which is exactly \eqref{newL2VI}.

\smallskip\noindent\emph{Step 2}
The scalar resolvent is continuous by \eqref{newscalar-lip},
therefore $x\mapsto r(x)=\mathscr R_{a,1}(h(x))$ is
measurable.  Moreover,
\[
 |r(x)|\le|\mathscr R_{a,1}(0)|
                   +\frac{|h(x)|}{a-\alpha}.
\]
Since $\mu(S)<\infty$, the constant term is in $L^2$ therefore $r\in L^2(S)$.  The pointwise minimum of
two measurable $L^2$ functions is again in $L^2$, so
$u\in L^2(S)$.

\smallskip\noindent\emph{Step 3}
Let $b\in\mathbb R$ and $e\in L^2(S)$ be fixed, and
consider $a_\tau=a+\tau b$, $h_\tau=h+\tau e$.
Write
\[
 r_\tau(x)=\mathscr R_{a_\tau,1}(h_\tau(x)),
 \qquad u_\tau(x)=\min\{g(x),r_\tau(x)\}.
\]
At almost every $x$, Proposition~\ref{scalar-res} gives
\begin{equation}\label{newpointlimit}
 \frac{r_\tau(x)-r(x)}\tau
 \longrightarrow
 \mathscr R_{a,1}'(h(x);e(x)-b r(x))=k(x).
\end{equation}
The derivative of the scalar function $s\mapsto\min(g(x),s)$
at $s=r(x)$ in a direction $k(x)$ is exactly
\eqref{newL2derivative}. Hence
\[
 \frac{u_\tau(x)-u(x)}\tau\longrightarrow q(x)
 \quad\text{for a.e. }x.
\]

\smallskip\noindent\emph{Step 4}
We want  to control the
quotients uniformly in $\tau$, not just pointwise. Observe that
$r_\tau$ solves
\[
 h(x)+\tau e(x)\in
 (a+\tau b)r_\tau(x)+\partial_Cj(r_\tau(x)),
\]
while $r$ solves
$h(x)\in ar(x)+\partial_Cj(r(x))$.
Compare the two inclusions with the same strongly
monotone operator $a_\tau I+\partial_Cj$ and also take one for $h(x)+\tau b r(x)$.  The calculations of Step 1 in Proposition~\ref{scalar-res} give
\[
 (a_\tau-\alpha)|r_\tau(x)-r(x)|
 \le\tau|e(x)-b r(x)|.
\]
For small $\tau$, $a_\tau-\alpha\ge(a-\alpha)/2$.
Since the minimum function is Lipschitz with constant $1$,
\begin{equation}\label{newmajorant}
 \left|\frac{u_\tau(x)-u(x)}\tau\right|
 \le\frac{2}{a-\alpha}
          \bigl(|e(x)|+|b|\,|r(x)|\bigr).
\end{equation}
The right-hand side belongs to $L^2(S)$ and is
independent of $\tau$ and by dominated convergence, we obtain
\begin{equation}\label{newL2strong}
 \left\|\frac{u_\tau-u}{\tau}-q\right\|_{L^2(S)}
 \longrightarrow0.
\end{equation}

\smallskip\noindent\emph{Step 5}
In Steps 3--4 we considered perturbations along the fixed direction
$(b,e)\in\mathbb R\times L^2(S)$.  Now we want to allow it to move.
Let $\tau\downarrow0$ and let
\[
 b_\tau\longrightarrow b\quad\text{in }\mathbb R,
 \qquad e_\tau\longrightarrow e\quad\text{in }L^2(S).
\]
Define the perturbed coefficients and RHSs by
\[
 \begin{aligned}
  a_\tau&=a+\tau b,
  &h_\tau&=h+\tau e,\\
  \widetilde a_\tau&=a+\tau b_\tau,
  &\widetilde h_\tau&=h+\tau e_\tau,
 \end{aligned}
\]
and denote their stationary solutions by
\[
 u_\tau=\mathcal F_{a_\tau}(h_\tau),\qquad
 \widetilde u_\tau=\mathcal F_{\widetilde a_\tau}(\widetilde h_\tau).
\]
Both functions belong to the same admissible set $U_g$, since the
obstacle $g$ istelf is not perturbed.  The goal is to prove that
\[
 \frac{\|\widetilde u_\tau-u_\tau\|_{L^2(S)}}{\tau}
 \longrightarrow0.
\]

Set $z_\tau=\widetilde u_\tau-u_\tau$.  In inequality
\eqref{newL2VI} for $u_\tau$  we choose $v=\widetilde u_\tau$. This gives
\begin{equation*}
 a_\tau(u_\tau,z_\tau)_{L^2}
 +J^0(u_\tau;z_\tau)
 \ge(h_\tau,z_\tau)_{L^2}.
\end{equation*}
In the inequality for $\widetilde u_\tau$, let's choose $v=u_\tau$. Thus
\begin{equation*}
 -\widetilde a_\tau(\widetilde u_\tau,z_\tau)_{L^2}
 +J^0(\widetilde u_\tau;-z_\tau)
 \ge-(\widetilde h_\tau,z_\tau)_{L^2}.
\end{equation*}
After adding these two inequalities and rearranging them we have
\begin{align*}
 &(\widetilde a_\tau\widetilde u_\tau
       -a_\tau u_\tau,z_\tau)_{L^2}\\
 &\qquad\le
 (\widetilde h_\tau-h_\tau,z_\tau)_{L^2}
 +J^0(u_\tau;z_\tau)
 +J^0(\widetilde u_\tau;-z_\tau).
\end{align*}
The scalar relaxed monotonicity assumption (C1) gives us
for almost every $x\in S$,

\begin{align*}
 &J^0(u_\tau;z_\tau)+J^0(\widetilde u_\tau;-z_\tau)\le\int_S\bigl[j^0(u_\tau(x);z_\tau(x))
       +j^0(\widetilde u_\tau(x);-z_\tau(x))\bigr]d\mu(x)\le\alpha\|z_\tau\|_{L^2(S)}^2.
\end{align*}
 Consequently,
\begin{align*}
 &(\widetilde a_\tau\widetilde u_\tau
       -a_\tau u_\tau,z_\tau)_{L^2}\\
 &\qquad\le
 (\widetilde h_\tau-h_\tau,z_\tau)_{L^2}
 +\alpha\|z_\tau\|_{L^2(S)}^2.
\end{align*}
We expand the term on the left as follows
\begin{align*}
 \widetilde a_\tau\widetilde u_\tau-a_\tau u_\tau
 &=\widetilde a_\tau(\widetilde u_\tau-u_\tau)
   +(\widetilde a_\tau-a_\tau)u_\tau\\
 &=\widetilde a_\tau z_\tau
   +\tau(b_\tau-b)u_\tau.
\end{align*}
Also,
$\widetilde h_\tau-h_\tau=\tau(e_\tau-e)$.
Hence, we obtain
\begin{align*}
 &(\widetilde a_\tau-\alpha)\|z_\tau\|_{L^2(S)}^2\\
 &\qquad\le
 \tau(e_\tau-e,z_\tau)_{L^2}
 -\tau(b_\tau-b)(u_\tau,z_\tau)_{L^2}\\
 &\qquad\le
 \tau\bigl(\|e_\tau-e\|_{L^2(S)}
       +|b_\tau-b|\,\|u_\tau\|_{L^2(S)}\bigr)
       \|z_\tau\|_{L^2(S)},
\end{align*}
therefore, dividing by $\tau\|z_\tau\|_{L^2(S)}$ produces
\[
 \frac{\|\widetilde u_\tau-u_\tau\|_{L^2(S)}}{\tau}
 \le
 \frac{\|e_\tau-e\|_{L^2(S)}
       +|b_\tau-b|\,\|u_\tau\|_{L^2(S)}}
      {\widetilde a_\tau-\alpha}.
\]
Since $a-\alpha>0$ and $b_\tau\to b$, for all sufficiently small
$\tau>0$ we have
\[
 \widetilde a_\tau-\alpha
 =a-\alpha+\tau b_\tau
 \ge\frac{a-\alpha}{2}>0.
\]
Hence the explicit estimate is
\begin{equation*}
 \frac{\|\widetilde u_\tau-u_\tau\|_{L^2(S)}}{\tau}
 \le\frac{2}{a-\alpha}
 \bigl(\|e_\tau-e\|_{L^2(S)}
       +|b_\tau-b|\,\|u_\tau\|_{L^2(S)}\bigr).
\end{equation*}

To finish, we check that $\|u_\tau\|_{L^2(S)}$ is uniformly bounded.
Step 4, specifically \eqref{newmajorant}, gives
\[
 \left\|\frac{u_\tau-u}{\tau}\right\|_{L^2(S)}
 \le\frac{2}{a-\alpha}
   \bigl(\|e\|_{L^2(S)}+|b|\,\|r\|_{L^2(S)}\bigr),
 \qquad r=\mathscr R_{a,1}(h).
\]
Therefore
\[
 \|u_\tau\|_{L^2(S)}
 \le\|u\|_{L^2(S)}
 +\frac{2\tau}{a-\alpha}
  \bigl(\|e\|_{L^2(S)}+|b|\,\|r\|_{L^2(S)}\bigr),
\]
which is bounded independently of sufficiently small $\tau$.
Because $\|e_\tau-e\|_{L^2(S)}\to0$ and
$|b_\tau-b|\to0$, it implies
\[
 \frac{\|\widetilde u_\tau-u_\tau\|_{L^2(S)}}{\tau}
 \longrightarrow0.
\]
Finally, by the triangle inequality,
\begin{align*}
 &\left\|\frac{\widetilde u_\tau-u}{\tau}-q\right\|_{L^2(S)}\\
 &\qquad\le
 \frac{\|\widetilde u_\tau-u_\tau\|_{L^2(S)}}{\tau}
 +\left\|\frac{u_\tau-u}{\tau}-q\right\|_{L^2(S)}
 \longrightarrow0,
\end{align*}
where the second term tends to zero by \eqref{newL2strong}.
This holds for every $b_\tau\to b$ in $\mathbb R$ and every
$e_\tau\to e$ in $L^2(S)$, which is exactly the claimed joint
Hadamard directional differentiability.
\smallskip\noindent\emph{Step 6}
For $h\in C([0,T];L^2)$, the path
$t\mapsto\mathcal F_a(h(t))$ is continuous by
\eqref{Flip}, and consequently bounded.  At every $t$,
Steps 1--5 establish the joint Hadamard limit for every
direction in $L^2$, so for a.e. $t$.
Moreover, for $e=0$ the comparison made in Step 4 gives
\[
 \left\|\frac{\mathcal F_{a+\tau b_\tau}(h(t))
                         -\mathcal F_a(h(t))}{\tau}\right\|_{L^2}
 \le C|b_\tau|\,\|\mathscr R_{a,1}(h(t))\|_{L^2}.
\]
The right-hand side is bounded uniformly in $t$ and
$\tau$, because $b_\tau\to b$ and the resolvent is
Lipschitz.  Thus the extra uniform bound in (D1)
holds. 
\end{proof}

\begin{corollary}[Sensitivity with nonlinear memory in the distributed contact model]
\label{cor:distributed-memory}
Let $(S,\mathscr A,\mu)$ be a finite measure space, $V=X=L^2(S)$,
$M=I$, $U=U_g$ as in \eqref{newU}, and let $j$ satisfy (C1)--(C3).
Fix $a>\alpha$ and take $A_{0,a}=aI$ and the potential $J$ from
\eqref{newJ}. Assume that the nonlinear memory $\mathcal H_a$ has the
form \eqref{nonlinmemory} and satisfies all the hypotheses of
Proposition~\ref{memoryexample}, with the parameter $\theta=a$.
Then the history-dependent solution map
\[
 (a,f)\longmapsto \mathcal S(a,f),\qquad
 (a,f)\in(\alpha,\infty)\times C([0,T];L^2(S)),
\]
is jointly Hadamard directionally differentiable into
$L^p(0,T;L^2(S))$ for every $1\le p<\infty$.
For a direction $(b,d)\in\mathbb R\times C([0,T];L^2(S))$, its derivative
$w\in L^\infty(0,T;L^2(S))$ is the unique solution of
\[
 w(t)=\mathcal F_a'\bigl(h(t);b,d(t)-\mathscr D(w)(t)\bigr)
 \quad\text{for a.e. }t\in(0,T),
 \qquad h=f-\mathcal H_a u,\quad u=\mathcal S(a,f),
\]
where the stationary derivative is given by
\eqref{newL2derivative} and the memory derivative $\mathscr D$ by
\eqref{memoryformula}, with $\vartheta=b$.
\end{corollary}
\begin{proof}
Theorem~\ref{newdistributed} establishes joint Hadamard directional
differentiability of $\mathcal F_a$ at every $h\in L^2(S)$. In particular,
for each $t$ and each $e\in L^2(S)$ the limit in (D1) exists and equals
\[
 D_t(e)=\mathcal F_a'\bigl(h(t);b,e\bigr).
\]
The required uniform bound for difference quotient corresponding to a perturbation of the parameter $a$ while keeping the stationary right-hand side $h(t)$ fixed, alsoholds. Indeed, for any $b_\tau\to b$, the comparison estimate used in
Step~6 of Theorem~\ref{newdistributed} gives, for all sufficiently small
$\tau>0$,
\[
 \sup_{t\in[0,T]}
 \left\|\frac{\mathcal F_{a+\tau b_\tau}(h(t))-
                     \mathcal F_a(h(t))}{\tau}\right\|_{L^2(S)}
 \le \frac{2|b_\tau|}{a-\alpha}
      \sup_{t\in[0,T]}\|\mathscr R_{a,1}(h(t))\|_{L^2(S)}<\infty.
\]
The last supremum is finite since $h\in C([0,T];L^2(S))$ and the
pointwise resolvent induces a Lipschitz map on $L^2(S)$. This verifies
(D1), including its uniform bound. By Proposition~\ref{memoryexample},
assumption (D2) holds and its derivative is precisely
\eqref{memoryformula}. Therefore all hypotheses of
Theorem~\ref{transfer} are satisfied with $V=X=L^2(S)$ and
$\theta=a$.
\end{proof}
\begin{remark}
	The author would like to thank prof. Krzysztof Bartosz for suggesting this line of research some time ago. A natural continuation of this work would be to allow general elliptic operator, not just scalar multiples of identity, but it has not yet been achieved by author. After that, adding time dependence to explicit calculations from Section 4 would be of value.
\end{remark}

\end{document}